\documentclass[11pt]{article}%
\usepackage{mathrsfs}
\usepackage{amsfonts}
\usepackage{amsmath,amssymb}
\usepackage{graphicx}%
\usepackage[hidelinks]{hyperref}

\providecommand{\U}[1]{\protect \rule{.1in}{.1in}}

\newtheorem{theorem}{Theorem}[section]
\newtheorem{corollary}[theorem]{Corollary}
\newtheorem{definition}[theorem]{Definition}

\newtheorem{lemma}[theorem]{Lemma}
\newtheorem{proposition}[theorem]{Proposition}

\newenvironment{proof}[1][Proof]{\noindent \textbf{#1.} }{\  $\Box$}
\numberwithin{equation}{section}

\newcommand{\Ehat}{\widehat{\mathbb E}}
\newcommand{\cP}{\mathcal P_G}
\newcommand{\cD}{\mathcal D}
\newcommand{\cK}{\mathcal K}
\newcommand{\ind}{\mathbf 1}
\newcommand{\qs}{\text{q.s.}}

\newcommand{\IG}{\mathcal I_G^1}
\newcommand{\Ploc}{\mathscr P_{\mathrm{osc}}^{\mathrm{loc}}}
\newcommand{\Posc}{\mathscr P_{\mathrm{osc}}}
\newcommand{\Dom}{\operatorname{Dom}}
\begin{document}

\title{\textbf{Predictability and Uniqueness of
	Finite-Variation Decompositions under \(G\)-Expectation
	 }}
\author{Yongsheng Song\thanks{State Key Laboratory of Mathematical Sciences, Academy of Mathematics and Systems Science, Chinese Academy of Sciences, Beijing 100190, China, and School of Mathematical Sciences, University of Chinese Academy of Sciences, Beijing 100049, China. Email: yssong@amss.ac.cn.}  }

\date{21 December 2026}
\maketitle

\begin{abstract}
Song~\cite{Song2019} proved that the decomposition of a generalized
\(G\)-It\^o process is unique. We investigate how far the class
of time integrals with \(M_G^1\) densities can be enlarged while
preserving this uniqueness. We first extend this class to oscillatory
predictable processes and then to locally oscillatory predictable
processes. Both extensions are strict. At each step, the decomposition
of a continuous finite-variation process into a predictable part and
a nonincreasing \(G\)-martingale remains unique whenever it exists,
and the domain of the dual predictable projection expands strictly.
Unlike the class of time integrals with \(M_G^1\) densities, neither enlarged class is closed under Jordan decomposition. Nevertheless, uniqueness holds in both classes without relying on this property.
Finally, both penalization and discrete-time approximation based on
conditional \(G\)-expectations can fail to recover a time integral
with an \(M_G^1\) density.
\end{abstract}



\section{Introduction}

Consider a continuous finite-variation process \(A\) starting at zero.
We seek a decomposition
\begin{equation}\label{eq:target}
 A=C+K,
\end{equation}
where \(K\) is a continuous nonincreasing \(G\)-martingale starting
at zero. Which processes should be admitted as the predictable part
\(C\)? The choice determines both the inputs that admit a decomposition
and whether \(A\) determines \(C\) uniquely.

Peng's \(G\)-expectation provides a stochastic calculus for volatility
uncertainty \cite{Peng2007,Peng2008}. In the one-dimensional model,
the canonical process is a \(G\)-Brownian motion, and its quadratic
variation ranges over the integrated variances of admissible controls.
Denis, Hu and Peng \cite{DHP} developed the capacity and function-space
framework associated with this family of laws. In particular, a
statement that holds under every representing law is a quasi-sure
statement. The representing laws may be mutually singular, as is
already the case for distinct constant variances.

A feature of the nonlinear model is that a continuous
\(G\)-martingale can be nonincreasing and nonconstant. For example,
both \(\langle B\rangle_t-\beta t\) and
\(\alpha t-\langle B\rangle_t\) are nonincreasing \(G\)-martingales
when \([\alpha,\beta]\) is the variance interval. Such terms appear
in the \(G\)-martingale decompositions established in
\cite{SongEvaluation2011,STZ2011} and in the theory of
\(G\)-BSDEs developed in \cite{HJPS2014}.
The decomposition into a stochastic integral and a nonincreasing
\(G\)-martingale is a separate question from whether that
nonincreasing term has a representation with an \(M_G^1\) coefficient.
The representation for terminal variables in \(\mathbb L_G^{p*}\)
established in \cite[Theorem 4.3 and Remark 4.4]{PSZ2014} uses the
oscillatory-norm completion \(\mathbb M_G^*\) for the second-order
coefficient. This
representation holds quasi-surely relative to the union of the
strictly interior volatility families.

The oscillatory test introduced in \cite{Song2012} separates
integrals of \(M_G^1\) processes against \(dt\) from those against
\(d\langle B\rangle_t\). The uniqueness theorem in
\cite[Theorem 3.10]{Song2019} applies to generalized \(G\)-It\^o
decompositions with an \(M_G^1\) time density and a general
nonincreasing \(G\)-martingale term. Identifying the time density in such a decomposition is also
used in the characterization of \(G\)-Sobolev spaces and in
probabilistic formulations of path-dependent PDEs
\cite{PengSong2015,Song2019}. In the related decomposition of
\(G\)-supermartingales, the penalization argument in \cite{LPS2018}
yields convergence of a combined finite-variation term.
Separating that term into a predictable
component and a nonincreasing \(G\)-martingale requires an additional
criterion.

Our starting point is the class \(\IG\) of time integrals with
\(M_G^1\) densities. Uniqueness for this class follows from the
finite-variation case of \cite[Theorem 3.10]{Song2019}.
We enlarge the class in two steps and prove
\begin{equation}\label{eq:hierarchy}
 \IG\ \subsetneq\ \Posc=\ker\cD\ \subsetneq\ \Ploc .
\end{equation}
At each level, we call \(C\) in \eqref{eq:target} the dual predictable
projection relative to the chosen class. Whenever a projection exists
at one level, uniqueness at the next level preserves its value.
In fact, the domains themselves satisfy
\[
 \Dom(\Pi_I)\subsetneq\Dom(\Pi_{\rm osc})
             \subsetneq\Dom(\Pi_{\rm loc}).
\]
Theorem~\ref{ex:strict} gives an explicit input in each difference.
In both cases the input is the negative of a nonincreasing
\(G\)-martingale.
The two extensions address different difficulties. For the first,
a time density may be difficult to identify even when the increments
of its integral are well behaved. Section~\ref{sec:global} tests those
increments directly. The difficulty is that the difference of two
nonincreasing \(G\)-martingales need not be a \(G\)-martingale.
In Section~\ref{sec:sep}, we adapt the volatility perturbation
argument of \cite{Song2019} to bound the expected absolute difference
of two such martingales at each fixed time, uniformly over strictly
interior volatility families with a given margin.
This estimate yields uniqueness for the global class without
requiring closure under Jordan decomposition.

For the second extension, a process may fail the global
oscillatory test but satisfy it after suitable localization.
In Section~\ref{sec:local-predictability}, we introduce locally
oscillatory predictable processes and establish uniqueness
by applying the global uniqueness result to localized processes.

Section~\ref{sec:projection-example} proves both strict
inclusions in \eqref{eq:hierarchy} by varying the phase
in a single construction. Section~\ref{sec:existence}
shows that both penalization and discrete conditional
\(G\)-expectations may fail to recover even a time integral
with an \(M_G^1\) density.

While uniqueness holds for each of the three predictable
classes, a general characterization of the domain of the
dual predictable projection remains open.
\section{Preliminaries}
\label{sec:preliminaries}

Fix \(T>0\) and let \(B\) be the canonical process on
\(\Omega=C_0([0,T];\mathbb R)\) with its canonical filtration.
We work with the one-dimensional \(G\)-expectation associated with
\[
G(a)=\tfrac12(\beta a^+-\alpha a^-),
\qquad 0<\alpha<\beta.
\]
Here \(a^+=\max(a,0)\) and \(a^-=\max(-a,0)\). Under the
\(G\)-expectation, \(B\) has stationary, independent \(G\)-normal
increments. Independence here is ordered. If \(Y\) is independent
of \(X\), then for each bounded Lipschitz test \(\psi\),
\(\Ehat[\psi(X,Y)]=\Ehat[\bar\psi(X)]\), where
\(\bar\psi(x)=\Ehat[\psi(x,Y)]\). A \(G\)-normal variable \(X\)
has the stability property that \(aX+b\bar X\) and
\(\sqrt{a^2+b^2}\,X\) have the same law for \(a,b\ge0\), where
\(\bar X\) is an independent copy of \(X\).
The transition
operator, applied to a bounded Lipschitz function \(\varphi\), is
\(u(t,x)=\Ehat[\varphi(x+B_t)]\). It solves the \(G\)-heat equation
\[
\partial_t u-G(\partial_{xx}u)=0,\qquad u(0,\cdot)=\varphi,
\]
in the viscosity sense. On a cylinder variable, the conditional
operator \(\Ehat_t\) is obtained by backward iteration of the
transition operator over the observation times (see \cite[Section 2]{Song2019} for instance). It satisfies the tower property and
acts by translation for quantities known at the conditioning time.
For \(p\ge1\), let \(L_G^p(\Omega_t)\) be the completion of bounded
Lipschitz cylinder variables observed through time \(t\) in the norm
\((\Ehat[|\xi|^p])^{1/p}\). Monotonicity and subadditivity give
\[
|\Ehat_t[\xi]-\Ehat_t[\zeta]|\le \Ehat_t[|\xi-\zeta|].
\]
Together with the tower property, this extends conditioning by
continuity on \(L_G^1\).

 Let $(\Omega_0,\mathcal F^W,\mathbb F^W,P_0)$ be a filtered
probability space carrying a standard Brownian motion $W$,
where $\mathbb F^W$ is the augmented natural filtration of $W$.
For each admissible control $h$, write
\[
X^h=\int_0^\cdot h_s\,dW_s,
\qquad
P_h=P_0\circ(X^h)^{-1}.
\] We take \(\cP\) to be the weak closure of the laws \(P_h\), where \(h\) is progressively measurable in the
filtration of a reference Brownian motion \(W\) and
\(\sqrt{\alpha}\le h\le\sqrt{\beta}\).
This is a weakly compact representing family \cite{DHP}.  For \(v\in[\alpha,\beta]\), we denote by \(P^{(v)}\)
the law of \(\sqrt v\,W\). In particular,
\[
 P^{(v)}=P_{\sqrt v},\qquad
 \langle B\rangle_t=vt,\quad P^{(v)}\text{-a.s.}
\]
We write \(\Ehat[X]=\sup_{P\in\cP}E_P[X]\) also for measurable \(X\) for
which the right-hand side is well defined. An assertion holds
quasi-surely if it holds almost surely for each \(P\in\cP\).
For \(X\in L_G^1(\Omega_T)\), the map \(P\mapsto E_P[X]\) is weakly
continuous on \(\cP\) \cite[Lemma 3.5]{Song2019}. Indeed, bounded
continuous cylinder variables approximate \(X\) in
\(\sup_{P\in\cP}E_P[|\cdot|]\), so \(P\mapsto E_P[X]\) is a uniform
limit of weakly continuous maps.

The \(G\)-quadratic variation \(Q=\langle B\rangle\) agrees with the
quadratic variation under each representing law. It satisfies,
simultaneously for \(0\le s\le t\le T\), the quasi-sure bounds
\[
\alpha(t-s)\le Q_t-Q_s\le\beta(t-s).
\]
A \(G\)-martingale \(M\) satisfies \(\Ehat_s[M_t]=M_s\) for \(s\le t\).
It is symmetric if both \(M\) and \(-M\) are \(G\)-martingales.
The stochastic integral against \(B\) is the symmetric martingale part
in the standard representation. In contrast, the conditional property
for a nonincreasing \(G\)-martingale can be realized by optimizing
over continuations of the law. With \(K_0=0\), the canonical example is
\begin{equation}\label{eq:standard-K}
K_t(\eta)=\int_0^t\eta_s\,dQ_s-\int_0^t2G(\eta_s)\,ds
\qquad(\eta\in M_G^1).
\end{equation}
On a step interval, the variance \(\beta\) for a nonnegative
coefficient and \(\alpha\) for a negative one makes the corresponding
increment zero. All other admissible variances give a nonpositive
increment. Iteration and \(M_G^1\) approximation give the standard
martingale property \cite{Peng2007,Song2012}.

Let \(\mathcal V\) be the linear space of adapted, quasi-surely continuous
finite-variation processes \(A\) with \(A_0=0\),
\(A_t\in L_G^1(\Omega_t)\) for all \(t\), and
\(\Ehat[V_T(A)]<\infty\), where \(V_T(A)\) denotes the pathwise total
variation on \([0,T]\). We identify processes up to quasi-sure
indistinguishability. Let \(M_G^0(0,T)\) be the class of bounded
adapted step processes on deterministic partitions with bounded Lipschitz
cylinder coefficients measurable at the left endpoint of each interval.
For \(p\ge1\), the spaces \(M_G^p(0,T)\) and \(H_G^p(0,T)\)
are the completions of this class in the norms
\[
\|f\|_{M_G^p}=\left(\Ehat\left[\int_0^T|f_s|^p\,ds\right]\right)^{1/p},
\qquad
\|f\|_{H_G^p}=
\left(\Ehat\left[\left(\int_0^T|f_s|^2\,ds\right)^{p/2}\right]\right)^{1/p}.
\]
For the BSDE discussion we use \(S_G^p(0,T)\) with the supremum
norm \((\Ehat[\sup_{0\le t\le T}|Y_t|^p])^{1/p}\), obtained by
completing adapted bounded Lipschitz cylinder processes as in
\cite{HJPS2014,LPS2018}.
For \(\xi\in L_G^r(\Omega_T)\) with \(r>1\), the martingale
decomposition theorem gives
\[
\Ehat_t[\xi]=\Ehat[\xi]+\int_0^t Z_s\,dB_s+K_t.
\]
It is unique with the normalization \(K_0=0\).
Here \(K\) is a continuous nonincreasing \(G\)-martingale and
\(Z\in H_G^p,\ K_T\in L_G^p\) for \(1\le p<r\)
\cite[Theorem 4.5]{SongEvaluation2011}. In this integrability range for
the terminal input, if the martingale has finite-variation paths,
the stochastic integral vanishes because it is a continuous
finite-variation local martingale under each representing measure.
The resulting nonincreasing component need not have the form
\eqref{eq:standard-K} in \(M_G^1\).

Let \(\cK\) denote the class of continuous nonincreasing
\(G\)-martingales \(K\) with \(K_0=0\) and
\(K_T\in L_G^1(\Omega_T)\), where a \(G\)-martingale satisfies
\(\Ehat_s[K_t]=K_s\) for \(s\le t\). In particular,
\(K\in\mathcal V\) since \(V_T(K)=-K_T\).

\subsection{Time integrals and the meaning of uniqueness}
\label{sec:time}
\begin{definition}[Dual predictable projection]
\label{def:dual-projection}
Let $\mathscr C$ be a nonempty subset of $\mathcal V$ and let $A\in\mathcal V$.
If there exists a unique $C\in\mathscr C$ such that
$A-C\in\cK$, then $C$ is called the \emph{dual predictable
projection} of $A$ relative to $\mathscr C$, denoted by
$\Pi_{\mathscr C}(A)$.
\end{definition}
Every process in \(\mathscr C+\cK\) admits a unique
decomposition into an element of \(\mathscr C\) and an
element of \(\cK\) if and only if
\begin{equation}\label{eq:uniqueness-criterion}
 (\mathscr C-\mathscr C)\cap(\cK-\cK)=\{0\}.
\end{equation}
Indeed, for \(C,D\in\mathscr C\) and \(K,L\in\cK\),
\[
 C+K=D+L\quad\Longleftrightarrow\quad C-D=L-K.
\]
This criterion does not require \(\mathscr C\) to be a linear space.

The terminology is motivated by the classical characterization
of a dual predictable projection as a predictable compensator
with a martingale remainder. In the present setting, the
remainder belongs to \(\cK\), and predictability is specified
by the choice of \(\mathscr C\).

Under \eqref{eq:uniqueness-criterion}, we have
\[
 \Dom(\Pi_{\mathscr C})=\mathscr C+\cK,
 \qquad
 \Pi_{\mathscr C}(C)=C,\quad C\in\mathscr C,
\]
since \(0\in\cK\). No linearity of \(\Pi_{\mathscr C}\)
is assumed.

The first choice is
\[
 \IG=\left\{\int_0^\cdot f_s\,ds:\ f\in M_G^1(0,T)\right\}.
\]
We abbreviate the projections for the three classes in
\eqref{eq:hierarchy} by \(\Pi_I,\Pi_{\rm osc},\Pi_{\rm loc}\),
respectively.

\begin{proposition}[Uniqueness for time integrals]\label{prop:base}
If \(A=\int_0^\cdot f_s\,ds+K=\int_0^\cdot g_s\,ds+L\) with
\(f,g\in M_G^1\) and \(K,L\in\cK\), then \(f=g\) in \(M_G^1\)
and \(K=L\) quasi-surely.
\end{proposition}
\begin{proof}
Apply \cite[Theorem 3.10]{Song2019} to
\(\int_0^\cdot(f_s-g_s)\,ds+K=L\) with zero stochastic integrand.
Theorem~\ref{thm:unique} below also gives a proof via oscillatory
tests, since equality of the primitives entails equality of their
densities \(dt\otimes P\)-a.e. under every \(P\in\cP\).
\end{proof}

For instance, \eqref{eq:standard-K} gives
\[
 \Pi_I\left(\int_0^\cdot\eta_s\,dQ_s\right)
 =\int_0^\cdot 2G(\eta_s)\,ds,\qquad \eta\in M_G^1.
\]
The proof in \cite{Song2019} uses the positive and negative parts of
the density. In a larger class one may have access only to the
primitive. We therefore seek a test that acts directly on its increments.

\section{From time integrals to oscillatory predictability}\label{sec:global}
A time integral with a step density accumulates asymptotically a
fraction \(\lambda\) of its increment on the first fraction \(\lambda\)
of each fine cell. This observation suggests the following tests.

For \(k\ge1\) and \(0<\lambda<1\), write
\[
J_{k,\lambda}
=\bigcup_{j=0}^{k-1}
\left(\frac{jT}{k},\frac{(j+\lambda)T}{k}\right],
\qquad
\delta^+_{k,\lambda}=\ind_{J_{k,\lambda}},
\qquad \delta^-_{k,\lambda}=1-\delta^+_{k,\lambda}.
\]
We use a bounded normalization of the centered weight in
\cite[proof of Theorem 3.6]{Song2019}:
\[
\delta_{k,\lambda}
=(1-\lambda)\delta^+_{k,\lambda}-\lambda\delta^-_{k,\lambda}
=\ind_{J_{k,\lambda}}-\lambda .
\]
This weight has zero mean on each cell and satisfies
\(|\delta_{k,\lambda}|\le1\) uniformly in \(k\) and \(\lambda\).
For each fixed \(\lambda\), the normalization multiplies the
centered test in \cite{Song2019} by \(1-\lambda>0\), so the
two weights give the same zero tests. Write
\[
d_\lambda(A)=\limsup_{k\to\infty}
\Ehat\left[\left|\int_0^T\delta_{k,\lambda}(s)\,dA_s\right|\right],
\qquad
(\theta\cdot A)_t=\int_0^t\theta_s\,dA_s .
\]
Define
\begin{equation}
\label{eq:functional}
\cD(A)=
\sup_{\substack{\theta\in M_G^0(0,T)\\|\theta|\le1}}
\sup_{0<\lambda<1} d_\lambda(\theta\cdot A).
\end{equation}
The integrals in \eqref{eq:functional} are pathwise
Lebesgue--Stieltjes integrals. Each tested integral is a finite sum
of bounded coefficients in \(L_G^1\) times increments in \(L_G^1\).
Since \(|\theta_s\delta_{k,\lambda}(s)|\le1\), its absolute value
is bounded by \(V_T(A)\). Consequently,
\begin{equation}\label{eq:variation-bound}
0\le \cD(A)\le \Ehat[V_T(A)]<\infty
\qquad (A\in\mathcal V).
\end{equation}

\begin{proposition}\label{prop:kernel}
The functional \(\mathcal D\) is a seminorm on \(\mathcal V\). Its kernel contains every
process of the form \(A_t=\int_0^t f_s\,ds\) with \(f\in M_G^1(0,T)\).
Moreover, \(A\in\ker\cD\) if and only if for each \(t\in[0,T]\) and
\(0<\lambda<1\),
\begin{equation}
	\label{eq:local}
	\lim_{k\to\infty}\Ehat\left[
	\left|\int_{J_{k,\lambda}\cap(0,t]}dA_s-\lambda A_t\right|
	\right]=0.
\end{equation}
\end{proposition}

\begin{proof}
For each fixed pair \((\theta,\lambda)\), the triangle inequality
applies before taking the upper expectation and the limit superior.
Taking the two suprema proves subadditivity. Absolute homogeneity follows
from the absolute value in \eqref{eq:functional}.

For the time-integral assertion, first take \(f\) to be an adapted step
process with cylinder coefficients. On the common refinement of its
partition and that of \(\theta\), the integrand multiplying
\(\delta_{k,\lambda}\) is constant in time and has finite \(G\)-expectation
of its absolute value. Integrals of \(\delta_{k,\lambda}\) over any fixed
interval tend to zero because only the two boundary cells contribute.
For general \(f\), use step approximation in
\(\|f\|_{M_G^1}=\Ehat[\int_0^T|f_s|\,ds]\).
The approximation error in the oscillatory integral is bounded in
upper \(L^1\) by \(\|f-f^n\|_{M_G^1}\), uniformly in \(k\) and \(\lambda\).
The choice \(\theta=\ind_{(0,t]}\) gives \eqref{eq:local} directly.
Conversely, subtract
the localized integrals at \(u\) and \(v\) to obtain
\(\Ehat[|\int_u^v\delta_{k,\lambda}\,dA|]\to0\) for every \(u<v\).
For a fixed step test \(\theta=\sum_i\xi_i\ind_{(t_i,t_{i+1}]}\)
with \(|\theta|\le1\), the upper expectation of the tested absolute
value is bounded by
\(\sum_i\Ehat[|\int_{t_i}^{t_{i+1}}\delta_{k,\lambda}\,dA|]\).
This finite sum tends to zero, which proves the converse.
\end{proof}

\begin{definition}[Global oscillatory predictability]
We call \(C\in\mathcal V\) \emph{oscillatory predictable} if
\(\cD(C)=0\), and write \(\Posc=\ker\cD\).
\end{definition}
Proposition~\ref{prop:kernel} gives \(\IG\subseteq\Posc\).
To extend Proposition~\ref{prop:base}, it remains to separate this
linear space from \(\cK-\cK\). We retain the volatility perturbation
used for time integrals and replace the splitting of the density by
two estimates for the difference of the martingales.

\section{Volatility perturbations and uniqueness of oscillatory
predictable decompositions}\label{sec:sep}

\subsection{Volatility perturbations}\label{subsec:perturbations}
A reference control \(h\) will be an \(m\)-step self-dependent control
in the sense of \cite{Song2019}. Put \(t_i=iT/m\). On
\((t_i,t_{i+1}]\), the control equals
\(\xi_i=\varphi_i(X^h_{t_i}-X^h_{t_{i-1}},\dots,X^h_{t_1}-X^h_{t_0})\),
where \(\xi_0\) is constant and the \(\varphi_i\) are bounded Lipschitz.
The coefficients are positive and their squares lie in
\([\alpha+\varepsilon,\beta-\varepsilon]\) for some
\(\varepsilon\in(0,(\beta-\alpha)/2)\).
The laws of these reference controls are weakly dense
in \(\cP\). To see this, clip the squared value of any admissible
control to \([\alpha+\varepsilon,\beta-\varepsilon]\) and then take the
positive square root. Clipping converges in the ordinary Brownian
\(L^2(dt\,dP_0)\) norm as \(\varepsilon\downarrow0\).
For fixed \(\varepsilon\), the density lemma for self-dependent step controls
gives approximation in the same norm with the same bounds
\cite[Lemma 3.1]{Song2019}. Equivalently for the law, any signed
coefficients in the approximating controls can be replaced by their
absolute values. The conditional law on each coarse cell, given
the preceding coarse increments, is that of an independent Brownian
increment process scaled by the prescribed standard deviation. This
law depends only on the absolute value of the coefficient.
The stochastic integral is continuous
from this norm to convergence in probability in the path supremum
norm, by the classical \(L^2\) martingale maximal inequality.

\begin{lemma}[Continuation]
\label{lem:continuation}
Let \(K\in\cK\), let \(0\le u<v\le T\) be deterministic, and let
\(h\) be an admissible volatility control. For every \(\gamma>0\),
there exists an admissible control \(\widetilde h\) on the same
reference Brownian space such that
\[
\widetilde h_s=h_s
\quad ds\otimes dP_0\text{-a.e. on }[0,u]\times\Omega_0,
\qquad
0\le E_{P_{\widetilde h}}[K_u-K_v]<\gamma,
\]
where \(P_{\widetilde h}\) is the law of
\(\int_0^\cdot \widetilde h_s\,dW_s\) on the canonical path space.
In particular,
\(P_{\widetilde h}|_{\mathcal F_u}=P_h|_{\mathcal F_u}\).
\end{lemma}

\begin{proof}
We include the argument of \cite[Lemma 3.4]{Song2019}.
By \cite[Theorem 5.4]{Song2011} at \(p=1\), choose a step process
\(\zeta\) with
\[
K_t(\zeta)=\int_0^t\zeta_s\,d\langle B\rangle_s
-\int_0^t2G(\zeta_s)\,ds,\qquad
\Ehat[|K_T-K_T(\zeta)|]<\gamma/2.
\]
Since both processes are \(G\)-martingales, for \(s=u,v\),
\[
 \Ehat[|K_s-K_s(\zeta)|]
 \le \Ehat\bigl[\Ehat_s[|K_T-K_T(\zeta)|]\bigr]<\gamma/2.
\]
Refine the partition of \(\zeta\) to include \(u\) and \(v\).
On each subinterval of \((u,v]\), evaluate the coefficient \(z\)
on the controlled path up to the left endpoint. Choose the variance
\(\beta\) if \(z\ge0\) and \(\alpha\) otherwise. On that subinterval
\(z\widetilde h_s^2=2G(z)\), so by the quadratic-variation formula
under \(P_{\widetilde h}\), \(K_v(\zeta)-K_u(\zeta)=0\) almost surely.
The sum of the two endpoint approximation errors has expectation
less than \(\gamma\). The estimate depends only on the law up to
\(v\), which permits further continuation.
\end{proof}

\begin{lemma}[Perturbation with small expected decrement]
\label{lem:perturbation}
Fix \(K\in\cK\) and a reference control \(h\) with interior
margin \(\varepsilon>0\) and coarse grid size \(m\). For any fixed
\(\lambda\in(0,1)\) with
\[
\lambda(\beta-\alpha)\le \varepsilon,
\]
there are laws \(P_k^K\in\cP\), indexed by \(k=2^n m\), such that
\begin{equation}
	\label{eq:perturbation}
	P_k^K\Rightarrow P_h,\qquad
	E_{P_k^K}\left[-\int_{J_{k,\lambda}}dK_s\right]\le\frac1k .
\end{equation}
\end{lemma}
This lemma is adapted from the proof of Theorem 3.6 in \cite{Song2019}.

\begin{proof}
Fix \(k=2^nm\) and construct the perturbed control \(h^n\) by
recursion using Lemma~\ref{lem:continuation}. The \(j\)-th fine cell
lies in the \(i\)-th coarse cell for \(i=\lfloor j/2^n\rfloor\),
with both indices starting at zero.

On a fine cell with left endpoint \(u\) and length
\(\Delta=T/k\), let \(a\) be the reference variance prescribed by
the coarse-grid rule evaluated on the perturbed path. It is known
at \(u\), since the preceding coarse increments have already been
constructed. Apply Lemma~\ref{lem:continuation} with
\(v=u+\lambda\Delta\) and \(\gamma=k^{-2}\), retaining the
new control through \(v\).
Write \(v_s\) for the variance rate on the first part of the cell.
On the rest of the cell use the constant variance rate \(b\), where
\[
 \bar v=\frac{1}{\lambda\Delta}\int_u^{u+\lambda\Delta}v_s\,ds,
 \qquad b=\frac{a-\lambda\bar v}{1-\lambda}.
\]
The value of \(b\) is known at the switching time. The bound on
\(\lambda\) gives
\[
\begin{aligned}
	(1-\lambda)(b-\alpha)
	&=(a-\alpha)-\lambda(\bar v-\alpha)
	\ge \varepsilon-\lambda(\beta-\alpha)\ge0,\\
	(1-\lambda)(\beta-b)
	&=(\beta-a)-\lambda(\beta-\bar v)
	\ge \varepsilon-\lambda(\beta-\alpha)\ge0.
\end{aligned}
\]
Thus \(b\in[\alpha,\beta]\), and we set \(h^n=\sqrt b\) on the
second part of the cell. The integrated variance over the entire
cell then equals \(a\Delta\). Proceeding cell by cell
preserves the laws up to the right endpoint of every completed
first part. Summing the corresponding \(k\) expected decrements
under the final law \(P_k^K=P_{h^n}\) gives the estimate in
\eqref{eq:perturbation}.

This construction is a mesh perturbation of \(h\) as in
\cite[Lemma 3.2 and Theorem 3.3]{Song2019}. In particular, conditional
on the past at each fine-grid point, the perturbed increment is
centered Gaussian with variance \(a\Delta\). Indeed, put
\(Y=X^{h^n}\). For \(r\in\mathbb R\), the stochastic exponential
with exponent \(ir(Y_s-Y_u)+\tfrac12r^2\int_u^s(h_q^n)^2\,dq\)
is a true martingale on the cell, as its modulus is bounded by
\(\exp(r^2\beta\Delta/2)\). At the right endpoint the integrated
variance equals the \(\mathcal F_u^W\)-measurable \(a\Delta\).
Hence
\[
E_{P_0}[e^{ir(Y_{u+\Delta}-Y_u)}\mid\mathcal F_u^W]
=e^{-r^2a\Delta/2}.
\]
This is the same conditional Gaussian kernel as for the reference
control, evaluated at the preceding grid values. Induction gives
equality of the fine-grid laws. The uniform estimate
\(E_{P_0}[|Y_t-Y_s|^4]\le C\beta^2|t-s|^2\), by the martingale
moment inequality, gives tightness. Any subsequential weak limit
agrees with \(P_h\) on each fixed coarser dyadic refinement by
continuity of the evaluation maps. The union of those grids is dense,
so these finite-dimensional laws determine \(P_h\).
\end{proof}

\subsection{Separation of nonincreasing \texorpdfstring{\(G\)}{G}-martingales}
\label{subsec:separation}
The perturbation in Lemma~\ref{lem:perturbation} makes the expected
decrement of one martingale small on \(J_{k,\lambda}\). Applying it
to each of two martingales in turn gives the following estimate.

\begin{theorem}[Separation of differences]\label{thm:separation}
Let \(K,L\in\cK\), \(R=L-K\), and let \(h\) be a reference
control with margin \(\varepsilon\). For every
\(0<\lambda\le\varepsilon/(\beta-\alpha)\) and \(t\in[0,T]\),
\begin{equation}\label{eq:separation-bound}
	d_\lambda\bigl(\ind_{(0,t]}\cdot R\bigr)
	\ge\lambda
	\max\{E_{P_h}[R_t^+],E_{P_h}[R_t^-]\}.
\end{equation}
Consequently, writing \(\mathcal P^{\varepsilon}_G\) for the weak closure
of the laws of all reference controls with this margin, we have
\begin{equation}\label{eq:interior-estimate}
 \sup_{P\in\mathcal P^{\varepsilon}_G}\sup_{t\le T} E_P[|R_t|]
 \le \frac{2(\beta-\alpha)}{\varepsilon}\,\cD(R).
\end{equation}
In particular, if \(\cD(L-K)=0\), then \(K=L\) quasi-surely as
processes.
\end{theorem}

\begin{proof}
Fix \(h,\lambda,t\) as in the statement and set
\(I_k=\int_{J_{k,\lambda}\cap(0,t]}dR_s\). The nonincreasing paths
of \(K\) and \(L\) give
\[
I_k\le -\int_{J_{k,\lambda}}dK_s,
\qquad
\lambda R_t^+\le|\lambda R_t-I_k|-\int_{J_{k,\lambda}}dK_s
\qquad\qs.
\]
The second inequality uses \(x^+\le |x-y|+y^+\) and the fact that
the upper bound on \(I_k\) is nonnegative.
Taking expectation under \(P_k^K\) gives
\[
\lambda E_{P_k^K}[R_t^+]
\le \Ehat\left[
\left|\int_0^t\delta_{k,\lambda}(s)\,dR_s\right|\right]+\frac1k,
\qquad k=2^nm.
\]
The left-hand side converges to \(\lambda E_{P_h}[R_t^+]\), since
\(R_t^+\in L_G^1\) and \(P_k^K\Rightarrow P_h\). The limit superior
of the first term on the right along this subsequence is bounded
by \(d_\lambda(\ind_{(0,t]}\cdot R)\). Hence
\[
\lambda E_{P_h}[R_t^+]
\le d_\lambda\bigl(\ind_{(0,t]}\cdot R\bigr).
\]
Apply the same argument to \(-R=K-L\) with \(P_k^L\) to bound
\(\lambda E_{P_h}[R_t^-]\). Both perturbations converge to the
same \(P_h\), and the absolute oscillatory integral is unchanged
by reversing the sign of \(R\). This proves \eqref{eq:separation-bound}.

For fixed \(t\), add the two sign bounds and use
\(d_\lambda(\ind_{(0,t]}\cdot R)\le\cD(R)\).
Weak continuity extends the resulting bound to \(\mathcal P^{\varepsilon}_G\).
Taking \(\lambda=\varepsilon/(\beta-\alpha)\) and then the supremum
over \(t\) proves \eqref{eq:interior-estimate}. The supremum in
time is outside the expectation.
If \(\cD(R)=0\), the bound gives \(E_{P_h}[|R_t|]=0\) for every
reference law. Weak density and the weak continuity of
\(P\mapsto E_P[|R_t|]\) give \(E_P[|R_t|]=0\) for every \(P\in\cP\).
Apply this conclusion at all times in a countable dense subset
and use path continuity to obtain quasi-sure indistinguishability.
\end{proof}

\begin{corollary}[Strict positivity]\label{cor:positive}
If \(K\in\cK\) is nonzero, then
\(0<\cD(K)\le\Ehat[-K_T]<\infty\).
\end{corollary}

\begin{proof}
Since \(K_0=0\) and \(K\) is nonincreasing and continuous,
\(\Ehat[-K_T]>0\) if \(K\) is nonzero. By weak density and
\(-K_T\in L_G^1\), some reference law has \(E_{P_h}[-K_T]>0\).
Apply \eqref{eq:separation-bound} at \(t=T\) with the pair
\((0,K)\). For each admissible \(\lambda>0\) at this reference law,
 	\[
\cD(K)\ge d_\lambda(K)
\ge \lambda E_{P_h}[-K_T]>0 .
\]
The upper bound follows from \eqref{eq:variation-bound} and
\(V_T(K)=-K_T\).
Thus strict positivity for a single martingale already follows
from a terminal test with \(\theta=1\).
\end{proof}

\subsection{Uniqueness of the decomposition}\label{sec:globalunique}
The separation estimate now gives uniqueness for the global class.

\begin{theorem}[Global uniqueness]\label{thm:unique}
Let \(A\in\mathcal V\). Suppose that
\[
A=C+K=D+L,
\qquad C,D\in\ker\cD,\qquad K,L\in\cK .
\]
Then \(C=D\) and \(K=L\), up to quasi-sure indistinguishability.
\end{theorem}

\begin{proof}
Proposition~\ref{prop:kernel} gives \(C-D\in\ker\cD\).
Since \(C-D=L-K\), Theorem~\ref{thm:separation} gives \(K=L\),
and substitution yields \(C=D\).
\end{proof}

It follows that \(\Dom(\Pi_{\rm osc})=\Posc+\cK\) and
\(\Pi_{\rm osc}(A)=\Pi_I(A)\) for every \(A\in\IG+\cK\).

\subsection{Comparison with earlier results}\label{sec:comparison}

\paragraph{The signed oscillatory test.}
The signed test introduced in \cite{Song2012} uses the alternating
weights \(\delta_k(t)=(-1)^j\) on \((jT/k,(j+1)T/k]\),
\(0\le j<k\), and is given by
\[
d(A)=\limsup_{k\to\infty}\Ehat\left[\int_0^T\delta_k(s)\,dA_s\right].
\]
This signed terminal test vanishes on \(\int f\,ds\) for
\(f\in M_G^1\) and is strictly positive on
\(\int\eta\,d\langle B\rangle\) for nonzero \(\eta\in M_G^1\).
These facts separate the two integrals and yield uniqueness
of the coefficient \(\eta\) in \(K(\eta)\) \cite[Section 3]{Song2012}.
Since \(\delta_{k,1/2}=\tfrac12\delta_{2k}\) on \((0,T]\),
our functional satisfies
\[
\cD(A)\ge d_{1/2}(A)
\ge\tfrac12\limsup_{k\to\infty}
\Ehat\left[\int_0^T\delta_{2k}(s)\,dA_s\right].
\]
The last expression involves only the even subsequence of the
signed test. The estimate \eqref{eq:separation-bound} uses absolute
values, variable cell proportions \(\lambda\), and localization to
deterministic intervals. It separates the processes \(K,L\in\cK\)
even when no \(M_G^1\) representation is available for either one.

\paragraph{Uniqueness for generalized \(G\)-It\^o processes.}
The proof of \cite[Theorem 3.6]{Song2019} uses a volatility
perturbation to show that a nonincreasing \(G\)-martingale in
\(\IG\) must vanish. The proof of \cite[Theorem 3.10]{Song2019}
then treats the difference of two nonincreasing \(G\)-martingales
by splitting the time density \(f\) into its positive and negative
parts. This step uses the fact that the Jordan components
\(\int_0^\cdot f_s^\pm\,ds\) still belong to \(\IG\).

In Theorem~\ref{thm:separation}, we perturb the same reference law
separately for \(K\) and \(L\). The two perturbations control the
positive and negative parts of \(L_t-K_t\) at each fixed time \(t\).
Thus Theorem~\ref{thm:unique} requires neither a time density for
\(C-D\) nor closure of \(\ker\cD\) under Jordan decomposition.
The quadratic example in Section~\ref{sec:projection-example} shows
that this closure fails for both enlarged classes.

The preceding results establish uniqueness for oscillatory
predictable processes. In the next section, we extend this
uniqueness result to a larger class obtained by localization.

\section{Weakly dense local oscillatory predictability}
\label{sec:local-predictability}
In the definition of \(d_\lambda\), the supremum over probability
measures is taken before the limit superior in \(k\).
Consequently, the probability measure may vary with the
oscillation frequency. As the linear-phase example in
Section~\ref{sec:projection-example} shows, a process may fail
the global oscillatory test even though it passes the test
after suitable localization.

Motivated by this observation, we introduce a local version
of oscillatory predictability. We require the localized processes
to be oscillatory predictable and the localizing weights to
increase to one at every time along almost every path under
each measure in a weakly dense subset of \(\cP\).

\subsection{Multipliers and pathwise covers}
Let \(\mathfrak M\) consist of nonnegative bounded step processes
on deterministic partitions with coefficients in \(L_G^1\) at the
left endpoints. We take their values at zero to be one for covering
purposes. In particular, a coefficient on \((u,v]\) may be a bounded
Lipschitz function of \(Q_u\). The class is closed under multiplication.
Indeed, a bounded \(L_G^1\) variable times an \(L_G^1\) variable
belongs to \(L_G^1\), by truncating the second factor and using
bounded cylinder approximations for the truncated product.

For \(\rho\in\mathfrak M\), finite sums of weighted increments
show that \(\rho\cdot A\in\mathcal V\) for \(A\in\mathcal V\).
Moreover,
\begin{align}
 A\in\ker\cD &\ \Longrightarrow\ \rho\cdot A\in\ker\cD,
 \label{eq:multiplier-D}\\
 K\in\cK &\ \Longrightarrow\ \rho\cdot K\in\cK.
 \label{eq:multiplier-K}
\end{align}
For \eqref{eq:multiplier-D}, split the test in \eqref{eq:local}
at the finitely many breakpoints of \(\rho\). On each resulting
interval \((u,v]\), the absolute value is bounded by
\(\|\rho\|_\infty|\int_u^v\delta_{k,\lambda}\,dA|\).
The upper expectation tends to zero by subtracting the tests at
\(u\) and \(v\). For \eqref{eq:multiplier-K}, if \(s\le t\)
belong to one step with coefficient \(\xi\), then
\(\Ehat_s[\xi(K_t-K_s)]=\xi\Ehat_s[K_t-K_s]=0\).
Iteration at the breakpoints gives the claim, since nonnegative
weights preserve monotonicity.

\begin{definition}[Weakly dense local oscillatory predictability]
\label{def:local-osc-predictability}
A process \(A\in\mathcal V\) is called \emph{locally oscillatory
predictable} if there exist a weakly dense subset
\(\mathcal P_A\subset\cP\) and a sequence
\((\theta_m)_{m\ge1}\subset\mathfrak M\) such that
\[
  0\le\theta_m\le1,\qquad
  \theta_m\le\theta_{m+1},
\]
and, for every \(P\in\mathcal P_A\),
\[
  \theta_m(t,\omega)\uparrow1
  \quad\text{for all }t\in[0,T],\quad P\text{-a.s.},
  \tag{L1}
\]
while
\begin{equation}\label{eq:local-osc-kernel}
  \theta_m\cdot A\in\ker\cD,\qquad m\ge1.
\end{equation}
We denote the class of such processes by
\(\mathscr P_{\mathrm{osc}}^{\mathrm{loc}}\). The weakly dense
family and the localizing sequence are allowed to depend on \(A\).
No linearity or closure under Jordan decomposition is included
in the definition.
\end{definition}

Condition (L1) is a pathwise covering condition under each law in
a weakly dense family. It is deliberately not a uniform
\(\sup_{P\in\cP}\)-condition. Since \(A\) has finite variation,
(L1) and dominated convergence imply, for every \(P\in\mathcal P_A\),
\begin{equation}\label{eq:local-variation-cover}
 E_P\left[\int_0^T(1-\theta_m)\,dV(A)\right]\longrightarrow0.
\end{equation}
The converse implication need not hold without additional
assumptions on the variation measure.

Taking all weights equal to one gives \(\Posc\subseteq\Ploc\).
The strength of (L1) is that the same weights recover integrals
against any continuous finite-variation process under each law of
the cover. In particular, they can be used against the difference
of two candidates.

\subsection{From global to local uniqueness}
\begin{theorem}[Uniqueness under separate weakly dense covers]
\label{thm:local-unique}
Suppose
\[
 A=C+K=D+L,
 \qquad K,L\in\cK,
 \qquad C,D\in\mathscr P_{\mathrm{osc}}^{\mathrm{loc}}.
\]
Then \(C=D\) and \(K=L\), up to quasi-sure indistinguishability.
The localizing sequences and their weakly dense representing
subfamilies for \(C\) and \(D\) need not coincide.
\end{theorem}

\begin{proof}
Write \(R=C-D=L-K\). Choose localizing sequences
\((\theta_m)\) and \((\varphi_n)\) for \(C\) and \(D\),
respectively, with weakly dense families \(\mathcal P_C\) and
\(\mathcal P_D\). For each pair \(m,n\), put
\(\psi=\theta_m\varphi_n\in\mathfrak M\). The identity
\[
 \psi\cdot A=\psi\cdot C+\psi\cdot K
           =\psi\cdot D+\psi\cdot L
\]
gives two \emph{global} decompositions. Indeed, by
\eqref{eq:multiplier-D}, \(\psi\cdot C=\varphi_n\cdot(\theta_m\cdot C)\)
and \(\psi\cdot D=\theta_m\cdot(\varphi_n\cdot D)\) belong to
\(\ker\cD\), while \eqref{eq:multiplier-K} applies to both remainders.
Theorem~\ref{thm:unique} now gives
\begin{equation}\label{eq:product-local-zero}
  (\theta_m\varphi_n)\cdot R=0
  \quad\text{quasi-surely},\qquad m,n\ge1.
\end{equation}

Fix \(n\) and \(P^{\prime}\in\mathcal P_C\). By (L1) for
\((\theta_m)\), and since \(dV(R)\) is a finite pathwise
measure, dominated convergence gives
\[
\begin{aligned}
 E_{P^{\prime}}\left[
  \sup_{t\le T}|(\varphi_n\cdot R)_t|
 \right]
 &\le E_{P^{\prime}}\left[
  \int_0^T(1-\theta_m)\varphi_n\,dV(R)\right]\\
 &\le E_{P^{\prime}}\left[
  \int_0^T(1-\theta_m)\,dV(R)\right]
 \longrightarrow0.
\end{aligned}
\]
Here \(E_{P^{\prime}}[V_T(R)]<\infty\), because
\(V_T(R)\le V_T(C)+V_T(D)\) and \(C,D\in\mathcal V\).
Thus \(\varphi_n\cdot R=0\), \(P^{\prime}\)-a.s. as a process.
For each fixed \(t\), the random variable
\((\varphi_n\cdot R)_t\) belongs to \(L_G^1\). Weak continuity
of \(P\mapsto E_P[|(\varphi_n\cdot R)_t|]\) and weak density
of \(\mathcal P_C\) therefore imply
\[
 \varphi_n\cdot R=0\quad\text{quasi-surely}
 \qquad\text{for every }n.
\]
Now fix \(P^{\prime\prime}\in\mathcal P_D\). Applying (L1) to
\((\varphi_n)\) and using the preceding quasi-sure identities,
\[
 E_{P^{\prime\prime}}\left[\sup_{t\le T}|R_t|\right]
 \le E_{P^{\prime\prime}}\left[
   \int_0^T(1-\varphi_n)\,dV(R)\right]\longrightarrow0.
\]
Hence \(R=0\), \(P^{\prime\prime}\)-a.s. for every \(P^{\prime\prime}\in\mathcal P_D\).
For each fixed \(t\), \(R_t\in L_G^1\), so weak continuity
and weak density of \(\mathcal P_D\) extend this equality to
every \(P\in\cP\). A countable dense set of times and path
continuity give \(R\equiv0\) quasi-surely. Thus \(C=D\)
and \(K=L\).
\end{proof}

The theorem uses separate weakly dense covers. In particular,
it does not require \(\mathscr P_{\mathrm{osc}}^{\mathrm{loc}}\)
to be closed under addition or subtraction, nor does it require
the two covering families to have a weakly dense intersection.

\begin{corollary}[Generalized \(G\)-It\^o decompositions]\label{cor:ito-local}
Suppose that, up to quasi-sure indistinguishability,
\[
 X=X_0+\int_0^\cdot Z_s\,dB_s+C+K
      =X_0+\int_0^\cdot \widetilde Z_s\,dB_s+\widetilde C+\widetilde K,
\]
where \(Z,\widetilde Z\in H_G^1(0,T)\),
\(C,\widetilde C\in\Ploc\) and \(K,\widetilde K\in\cK\).
Then \(Z=\widetilde Z\) in \(H_G^1\), and \(C=\widetilde C\),
\(K=\widetilde K\) up to quasi-sure indistinguishability.
\end{corollary}
\begin{proof}
Under each \(P\in\cP\), the integral of \(Z-\widetilde Z\) against
\(B\) is a continuous local martingale of finite variation starting at
zero. It vanishes, so its quadratic variation satisfies
\[
 0=\int_0^T|Z_s-\widetilde Z_s|^2\,dQ_s
 \ge\alpha\int_0^T|Z_s-\widetilde Z_s|^2\,ds
 \quad P\text{-a.s.}
\]
Since \(\alpha>0\), the \(H_G^1\) norm of the difference is zero.
Theorem~\ref{thm:local-unique} identifies the two remaining terms.
\end{proof}

The three projections agree wherever the smaller projection exists.
We next show that each enlargement admits new inputs.

\section{Two phases and two strict extensions}\label{sec:projection-example}
Write \(c=\beta-\alpha\). For \(\eta\in M_G^1\) the identity
\[
 -K(\eta)=c\int_0^\cdot|\eta_s|\,ds+K(-\eta)
\]
puts \(-K(\eta)\) in \(\Dom(\Pi_I)\). We call two members of
\(\cK\) dual relative to a given class if their sum belongs to that
class. The identity suggests looking for dual pairs whose predictable
parts lie successively outside the two smaller classes.

\begin{theorem}[Strict inclusions]\label{ex:strict}
For each \(p\in\{1,2\}\) there are \(K^{[p]},L^{[p]}\in\cK\)
and a time integral \(C^{[p]}\) of a bounded adapted process such that
\[
 -K^{[p]}=C^{[p]}+L^{[p]},\qquad
 C^{[2]}\in\Posc\setminus\IG,\qquad
 C^{[1]}\in\Ploc\setminus\Posc .
\]
For neither \(p=1\) nor \(p=2\) does \(K^{[p]}\) admit a standard \(M_G^1\) representation.
Both inclusions in \eqref{eq:hierarchy} are strict, and so are
\begin{equation}\label{eq:domains}
 \Dom(\Pi_I)\subsetneq\Dom(\Pi_{\rm osc})
             \subsetneq\Dom(\Pi_{\rm loc}).
\end{equation}
\end{theorem}

We prove the theorem in stages. Both phases give small ordinary
primitives. What distinguishes them is whether cancellation persists
uniformly over the frequencies of the oscillatory tests.

\subsection{The common construction}
Fix \(0<t_0<T\). Choose
\(a\in(\alpha,\beta)\), and let \(a_n\ne a\) be distinct
numbers in \((\alpha,\beta)\) converging to \(a\). Put
\(x_*=at_0\) and \(x_n=a_nt_0\). Choose pairwise disjoint
open intervals \(I_n\) around \(x_n\), with
\(\overline I_n\cap\{x_*\}=\varnothing\), whose only possible
accumulation point is \(x_*\). Let \(b_n:\mathbb R\to[0,1]\)
be Lipschitz, supported in \(I_n\), and satisfy
\(b_n(x_n)=1\).

For \(p=2\) (quadratic phase) or \(p=1\) (linear phase), put
\[
 q_n(t)=\cos\bigl(n(t-t_0)^p\bigr),\qquad
 e_n=\sup_{t_0\le t\le T}\left|\int_{t_0}^t q_n(s)\,ds\right|.
\]
We suppress the superscript \([p]\) while working with either phase.
For \(p=1\), \(e_n\le1/n\). For \(p=2\), \(e_n\le4/\sqrt n\)
by the zero-frequency estimate in Section~\ref{sec:quadratic}.
In particular \(e_n\to0\) in both cases.
On \([t_0,T]\) set
\[
U_t^n=\int_{t_0}^t q_n(s)(dQ_s-a\,ds),\qquad
r_t^n=\left(1-n\sup_{t_0\le u\le t}|U_u^n|\right)^+ .
\]
The value of \(Q_{t_0}\) selects at most one index on each path.
The oscillation \(q_n\) has a small time primitive, but integrating
it against \(dQ\) can correlate the variance rate with its sign.
The factor \(r^n\) vanishes from the first time the running maximum
of \(|U^n|\) reaches \(1/n\). In contrast, whenever \(dQ_s=a\,ds\)
after \(t_0\), one has \(U^n=0\) and \(r^n=1\) throughout that interval.
For fixed \(n\), \(U^n,r^n\) are adapted, have deterministic time
Lipschitz bounds and have \(L_G^1\) time sections. The latter follows
by deterministic Riemann sums for \(U^n\) and finite-grid maxima
for \(r^n\). Set
\[
h_t^{(N)}=\ind_{(t_0,T]}(t)
\left[1+\sum_{n=1}^N b_n(Q_{t_0})r_t^nq_n(t)\right].
\]
Left-step approximation on the two sides of \(t_0\) gives
\(h^{(N)}\in M_G^1\). Disjointness gives \(0\le h^{(N)}\le2\).
Let
\[
K^{(N)}=K(h^{(N)}),\qquad L^{(N)}=K(-h^{(N)}),\qquad
C^{(N)}=c\int_0^\cdot h_s^{(N)}\,ds .
\]
Then \(-K^{(N)}=C^{(N)}+L^{(N)}\).

For any $t_0\le v\le u\le T$, integration by parts gives
\[
 \int_v^u r_s^n\,dU_s^n
 =r_u^nU_u^n-r_v^nU_v^n
 -\int_v^u U_s^n\,dr_s^n.
\]
Since $r^n$ is nonincreasing,
$|r_s^nU_s^n|\le r_s^n/n$, and the measure $-dr_s^n$
is supported on $\{|U_s^n|\le 1/n\}$, we obtain
\[
 \left|\int_v^u r_s^n\,dU_s^n\right|
 \le \frac{r_u^n+r_v^n}{n}
      +\frac{r_v^n-r_u^n}{n}
 =\frac{2r_v^n}{n}
 \le\frac2n.
\]
 More generally, for \(F(t)=\int_{t_0}^t f(s)\,ds\)
and \(t_0\le v<u\), the bound
\[
\left|\int_v^u r_s^n f(s)\,ds\right|\le 2\sup_t|F(t)|
\]
follows by bounding the two boundary terms by
\((r_u^n+r_v^n)\|F\|_\infty\) and the remaining integral by
\((r_v^n-r_u^n)\|F\|_\infty\). Their sum is
\(2r_v^n\|F\|_\infty\le 2\|F\|_\infty\).
With \(f=q_n\),  we get
\[
\left|\int_v^u r_s^nq_n(s)\,ds\right|
\le2e_n.
\]
Since \(q_n\,dQ=dU^n+a q_n\,ds\),  we have \[\left|\int_v^u r_s^nq_n(s)\,dQ(s)\right|
\le2/n+2ae_n.\]
For the sharper bounds below, use
\(q_n(dQ-b\,ds)=dU^n+(a-b)q_n\,ds\) with \(b=\alpha,\beta\).
Thus
\[
 \left|\int_v^u r_s^nq_n(s)(dQ_s-b\,ds)\right|
 \le 2/n+2|a-b|e_n.
\]
Since \(h^{(N)}\ge0\), the bounds for \(b=\beta\) and \(b=\alpha\)
apply to the oscillatory terms in \(K^{(N)}\) and \(L^{(N)}\),
respectively. Since at most one index is active per path,
\(K^{(N)},L^{(N)},C^{(N)}\) converge uniformly in time outside a polar
set with deterministic error bounds, to \(K,L,C\).  Precisely,
\[
\sup_{t\le T}|C_t-C_t^{(N)}|
\le 2c\sup_{n>N}e_n, \quad \sup_{t\le T}|K_t-K_t^{(N)}|+\sup_{t\le T}|L_t-L_t^{(N)}|\le
\sup_{n>N}
\left(\frac4n+2ce_n\right).
\]
Their time sections
belong to \(L_G^1\). Conditional \(G\)-expectation is continuous in
\(L_G^1\), so \(K,L\in\cK\), and \(-K=C+L\).
These limits have continuous paths, and \(0\le h^{(N)}\le2\)
gives deterministic variation bounds. Thus \(C\in\mathcal V\).
Set \(H=C/c\). We next locate \(C\) in the hierarchy.

\paragraph{Why neither phase admits an \(M_G^1\) density.}
Let \(P_n\) have deterministic variance \(a_n\) before \(t_0\)
and \(a\) afterwards, and let \(P_*\) have constant variance \(a\).
Coupling the stochastic integrals against the same Brownian motion,
their difference is
\((\sqrt{a_n}-\sqrt a)W_{t\wedge t_0}\). It tends to zero uniformly
in time almost surely, so \(P_n\Rightarrow P_*\). The time density of \(C\)
on \((t_0,T]\) is \(c(1+q_n)\) under \(P_n\), since \(U^n=0\) there.
Under \(P_*\) it is \(c\). If \(C=\int_0^\cdot g_s\,ds\) with
\(g\in M_G^1\), uniqueness of the time density under each measure
and \(F=\int_{t_0}^T|g_s-c|\,ds\in L_G^1\) would imply
\[
E_{P_*}F=0,\qquad
\liminf_n E_{P_n}F\ge c\lim_n\int_{t_0}^T q_n(s)^2\,ds
=\tfrac c2(T-t_0)>0.
\]
Here \(|q_n|\ge q_n^2\), and the last limit follows from the
unweighted primitive estimate at frequency \(2n\).
This contradicts weak continuity of \(P\mapsto E_P F\).

The same estimate distinguishes convergence under each law from
uniform convergence over laws. Let \(h=\lim_N h^{(N)}\) pointwise.
Disjointness of the supports gives \(0\le h\le2\) and
\(C=c\int_0^\cdot h_s\,ds\). Bounded convergence gives
\(E_P\int_0^T|h^{(N)}_s-h_s|\,ds\to0\) for each \(P\).
For \(n>N\), this expectation under \(P_n\) equals
\(\int_{t_0}^T|q_n(s)|\,ds\), so convergence is not uniform over
\(\cP\).

\subsection{Quadratic phase and global cancellation}\label{sec:quadratic}
Take \(p=2\), so that \(q_n(s)=\cos(n(s-t_0)^2)\). We show that
the cancellation of \(q_n\) persists uniformly over all test grids:
\[
 \omega_n=\sup_{\substack{k\ge1,\ 0<\lambda<1\\ t_0\le t\le T}}
 \left|\int_{t_0}^t q_n(s)\delta_{k,\lambda}(s)\,ds\right|
 \longrightarrow0.
\]

First, for every \(\omega\in\mathbb R\) and \(t_0\le t\le T\),
\begin{equation}\label{eq:quadratic-mode}
 \left|\int_{t_0}^t q_n(s)e^{i\omega s}\,ds\right|
 \le 4/\sqrt n.
\end{equation}
Indeed, write the cosine as the average of two exponentials. For
\(\sigma=\pm1\), completing the square and substituting
\(x=\sqrt n(s-t_0+\sigma\omega/(2n))\) gives
\[
 \left|\int_{t_0}^t e^{i[\sigma n(s-t_0)^2+\omega s]}\,ds\right|
 =\frac1{\sqrt n}\left|\int_I e^{i\sigma x^2}\,dx\right|,
\]
where \(I\) is the image of \([t_0,t]\) under this substitution.
For \(1\le a<b\), integration by parts gives
\[
 \left|\int_a^b e^{i\sigma x^2}\,dx\right|
 \le \frac1{2a}+\frac1{2b}+\int_a^b\frac{dx}{2x^2}
 =\frac1a\le1 .
\]
The same bound holds on the negative tail by symmetry, and the
part of \(I\) in \([-1,1]\) contributes at most \(2\).
This proves \eqref{eq:quadratic-mode}. Taking \(\omega=0\) also
gives the bound \(e_n\le4/\sqrt n\) used in the common construction.

On \(\mathbb T=\mathbb R/\mathbb Z\), let
\(w_\lambda(y)=\ind_{(0,\lambda]}(y)-\lambda\) for \(0\le\lambda\le1\).
Since \(\|w_\lambda-w_\mu\|_{L^1(\mathbb T)}\le 2|\lambda-\mu|\), the map \(\lambda\mapsto w_\lambda\) is Lipschitz continuous from \([0,1]\) into \(L^1(\mathbb T)\). Consequently, its image is compact in \(L^1(\mathbb T)\). By density of trigonometric polynomials and
compactness, for every \(\varepsilon>0\) there are finitely many
polynomials \(p_j(y)=\sum_\ell c_{j,\ell}e^{2\pi i\ell y}\),
\(1\le j\le J\), such that
\[
 \sup_{0\le\lambda\le1}\min_{1\le j\le J}
 \|w_\lambda-p_j\|_{L^1(\mathbb T)}<\varepsilon .
\]
For each \(\lambda\), choose such a \(p_j\). Since
\(\delta_{k,\lambda}(s)=w_\lambda(ks/T)\) almost everywhere and
\([0,T]\) contains \(k\) full periods,
\[
 \int_0^T|w_\lambda(ks/T)-p_j(ks/T)|\,ds
 =T\|w_\lambda-p_j\|_{L^1(\mathbb T)}<T\varepsilon .
\]
Using \(|q_n|\le1\) for the error and applying
\eqref{eq:quadratic-mode} at frequencies \(2\pi\ell k/T\) gives
\[
 \omega_n\le T\varepsilon+\frac{C_\varepsilon}{\sqrt n},
 \qquad C_\varepsilon=4\max_{1\le j\le J}\sum_\ell|c_{j,\ell}|.
\]
Thus \(\limsup_n\omega_n\le T\varepsilon\) for every
\(\varepsilon>0\), proving the claim.

Fix a step test \(\theta\) with \(|\theta|\le1\) and \(m\) intervals
after refinement at \(t_0\). At most one branch is active on each
path. Applying the integration-by-parts bound from the common
construction with \(f=q_n\delta_{k,\lambda}\) on each interval gives
\[
 \left|\int_0^T\theta_s\delta_{k,\lambda}(s)\,d(C-C^{(N)})_s\right|
 \le 2cm\sup_{n>N}\omega_n \qquad\qs.
\]
Since \(C^{(N)}\in\ker\cD\), the triangle inequality gives
\(d_\lambda(\theta\cdot C)\le 2cm\sup_{n>N}\omega_n\).
Letting \(N\to\infty\) yields \(C\in\ker\cD\).
Consequently \(C^{[2]}\in\Posc\setminus\IG\), and
Theorem~\ref{thm:unique} gives
\(\Pi_{\rm osc}(-K^{[2]})=C^{[2]}\).

\paragraph{Failure of closure under Jordan decomposition.}
The quadratic phase also explains why the uniqueness proofs avoid
Jordan decomposition. Set \(X_t=C_t^{[2]}-c(t-t_0)^+\).
By linearity, \(X\in\Posc\subset\Ploc\). Under \(P_n\) its density
after \(t_0\) is \(cq_n\), whereas under \(P_*\) it vanishes.
The same estimate used to exclude an \(M_G^1\) density gives
\[
 E_{P_*}[V_T(X)]=0,\qquad
 \liminf_{n\to\infty}E_{P_n}[V_T(X)]
 =c\liminf_{n\to\infty}\int_{t_0}^T |q_n(s)|\,ds
 \ge \tfrac c2(T-t_0).
\]
Since \(P_n\Rightarrow P_*\), we have \(V_T(X)\notin L_G^1\).
As \(X_T\in L_G^1\), neither \((V_T(X)+X_T)/2\) nor
\((V_T(X)-X_T)/2\) belongs to \(L_G^1\). Thus both Jordan components
lie outside \(\mathcal V\).

\subsection{Linear phase and recovery by localization}
\label{subsec:linear-phase-local}
Now take \(p=1\). We first show that the global test detects an
oscillation. We then remove the high frequencies by a weight known at
\(t_0\).

\paragraph{Resonance with the grid.}
By simultaneous
recurrence on the two-dimensional torus, there is a sequence
of integers \(n_j\to\infty\) and integers \(k_j\to\infty\)
such that
\[
 \frac{n_jT}{2\pi}-k_j\longrightarrow0,
 \qquad
 \frac{n_jt_0}{2\pi}-\ell_j\longrightarrow0
\]
for suitable integers \(\ell_j\). Hence
\[
 \sup_{s\in[t_0,T]}
 \left|q_{n_j}(s)-\cos\left(\frac{2\pi k_js}{T}\right)\right|
 \longrightarrow0.
\]
For completeness, partition the unit square \([0,1)^2\) into \(N^2\) equal squares and consider the \(N^2+1\) points obtained by taking the fractional parts of the two coordinates of \(r(T,t_0)/(2\pi)\), for \(r=0,1,\ldots,N^2\). By the pigeonhole principle, there exist two indices \(0\leq r_1^N<r_2^N\leq N^2\) whose corresponding points lie in the same square. Set \(n_N=r_2^N-r_1^N\). Then there exist integers \(k_N,\ell_N\) such that
\[
\left|\frac{n_NT}{2\pi}-k_N\right|\leq\frac1N,
\qquad
\left|\frac{n_Nt_0}{2\pi}-\ell_N\right|\leq\frac1N.
\]
If \((n_N)\) is unbounded, we extract a subsequence tending to infinity. Otherwise, some positive integer \(n_*\) occurs infinitely often, in which case both \(n_*T/(2\pi)\) and \(n_*t_0/(2\pi)\) are integers, and we may take \(n_j=jn_*\). The mean over a full cell at \(\lambda=1/4\) is
\[
 \int_0^1\cos(2\pi y)(\ind_{(0,1/4]}(y)-1/4)\,dy=\frac1{2\pi}.
\]
The boundary error is \(O(k_j^{-1})\), hence
\[
 \int_{t_0}^T
 \cos\left(\frac{2\pi k_js}{T}\right)
 \delta_{k_j,1/4}(s)\,ds
 \longrightarrow\frac{T-t_0}{2\pi}.
\]

Under the law \(P_{n_j}\) of the common construction,
\(Q_{t_0}=a_{n_j}t_0=x_{n_j}\), so the \(n_j\)-th branch is
active, while \(U^{n_j}=0\) and \(r^{n_j}=1\) after \(t_0\).
Thus \(h=1+q_{n_j}\) there. The constant part has vanishing
centered-grid integral, and consequently
\[
\begin{aligned}
 \cD(H)
 &\ge d_{1/4}(H)\\
 &\ge\limsup_{j\to\infty}
 E_{P_{n_j}}\left[
 \left|\int_0^T\delta_{k_j,1/4}(s)\,dH_s\right|
 \right]\\
 &\ge\frac{T-t_0}{2\pi}>0.
\end{aligned}
\]
\paragraph{A weakly dense cover.}
Only branches with \(Q_{t_0}\) close to \(x_*\) can have arbitrarily
large indices.
\[
 \chi_m(x)=\bigl(m|x-x_*|-1\bigr)^+\wedge1,
 \qquad
 \theta_m(t)=
 \ind_{[0,t_0]}(t)+\chi_m(Q_{t_0})\ind_{(t_0,T]}(t).
\]
For each fixed \(m\), only finitely many supports \(I_n\)
intersect \(\{|x-x_*|\ge1/m\}\). Consequently
\(\theta_m\cdot H\) is the time integral of a finite sum of
\(M_G^1\) densities, and
\[
 \theta_m\cdot H\in\ker\cD.
\]
Also \(\theta_m\uparrow1\) on every path for which
\(Q_{t_0}\ne x_*\).

The family
\[
 \mathcal P_*=\{P\in\cP:P(Q_{t_0}=x_*)=0\}
\]
is weakly dense in \(\cP\). Indeed, given any strong volatility
control, modify it only on \((t_0-\delta,t_0]\). At time
\(t_0-\delta\), let \(Z_\delta\) be the accumulated quadratic
variation. Choose two distinct admissible constant variances
\(c_1,c_2\). The two candidate terminal values
\(Z_\delta+\delta c_1\) and \(Z_\delta+\delta c_2\)
are distinct, so at least one differs from \(x_*\). Choose the
first such value by an \(\mathcal F^W_{t_0-\delta}\)-measurable
rule and use the corresponding variance on the final interval.
The perturbed law assigns probability one to
\(Q_{t_0}\ne x_*\). Coupling with the original control on the
same Brownian space gives
\[
 E\left[\sup_{t\le T}|X_t^\delta-X_t|^2\right]
 \le4(\sqrt\beta-\sqrt\alpha)^2\delta,
\]
so the perturbed laws converge weakly to the original law.
Since strong-control laws are weakly dense in \(\cP\),
\(\mathcal P_*\) is weakly dense. It follows that
\[
 H\in\mathscr P_{\mathrm{osc}}^{\mathrm{loc}}.
\]
Here the exceptional law \(P_*\) gives \(Q_{t_0}=x_*\) probability
one. Thus these weights need not exhaust the interval under every law.
Since \(C=cH\), we obtain \(C^{[1]}\in\Ploc\setminus\Posc\).
Theorem~\ref{thm:local-unique} gives
\(\Pi_{\rm loc}(-K^{[1]})=C^{[1]}\).

\paragraph{Completion of the proof of Theorem~\ref{ex:strict}.}
If \(-K^{[2]}\) admitted a decomposition with predictable part
in \(\IG\), global uniqueness would put \(C^{[2]}\) in \(\IG\).
Likewise a global decomposition of \(-K^{[1]}\) would, by local
uniqueness, put \(C^{[1]}\) in \(\Posc\). These contradictions
prove \eqref{eq:domains}. A standard representation for either
martingale would put its negative in \(\Dom(\Pi_I)\) by the identity
at the beginning of this section. This proves the remaining assertion.
\hfill\(\Box\)

\section{Can approximation recover the projection?}
\label{sec:existence}
In both examples, a pair of nonincreasing \(G\)-martingales gives
the projection explicitly. For a general input we may have
no such pair at hand. We examine two approximation schemes, starting
with a necessary test that is common to all three classes.
If \(A\in\IG\), the decomposition \(A=A+0\) and the three uniqueness
results give
\[
 \Pi_I(A)=\Pi_{\rm osc}(A)=\Pi_{\rm loc}(A)=A.
\]
Thus any scheme that computes one of these projections throughout
its domain must recover every such \(A\). We keep \(A_0=0\).

\subsection{Two recovery schemes}
For a continuous finite-variation process \(A\in S_G^1\), consider,
whenever it is well posed in the usual \(G\)-BSDE spaces, the
penalized equation
\[
Y_t^n=A_T+\int_t^T n(A_s-Y_s^n)\,ds
-\int_t^T Z_s^n\,dB_s-(K_T^n-K_t^n),
\]
The linear discount formula gives
\[
Y_t^n-A_t=\Ehat_t\left[\int_t^T e^{-n(s-t)}\,dA_s\right].
\]
In forward time the drift is \(n(Y_t^n-A_t)\,dt\). Its integral is
\[
L^nA(u)=\int_0^u \Ehat_t\left[\int_t^T n e^{-n(s-t)}\,dA_s\right]dt.
\]
For time integrals with density in \(M_G^1\), we use the last
formula directly, independently of BSDE solvability. For fixed \(n\),
the inner integral is continuous in \(t\) in \(L_G^1\), by step
approximation with error at most \(n\|h-\bar h\|_{M_G^1}\).
Conditioning at \(t\) preserves this continuity by contraction and
the \(L_G^1\)-continuity of \(t\mapsto\Ehat_t[X]\) for fixed
\(X\in L_G^1\) (first for cylinder variables, then by approximation).
Thus the outer integral is well defined in \(L_G^1\).
In the decomposition of \(G\)-supermartingales, the penalization
argument in \cite[Lemma 3.9 and Remark 3.10]{LPS2018} controls
the combined term, which in our sign convention is \(L^nA+K^n\).

For a deterministic partition \(\pi=(t_i)\) of \([0,T]\), set
\[
u_t^\pi(A)=\sum_{t_{i+1}\le t}
\Ehat_{t_i}[A_{t_{i+1}}-A_{t_i}].
\]
Alongside recovery of \(A\) by \(u^\pi(A)\), one can impose the
two-sided test
\(\limsup_{|\pi|\to0}\Ehat[u_T^\pi(A)+u_T^\pi(-A)]=0\).
These sums use conditional \(G\)-expectations. Replacing them by
\(E_P[\cdot\mid\mathcal F_{t_i}]\) produces a separate, classical
scheme.

Let \(\mathcal M_G^1\) denote the completion of the same step
class as \(M_G^1\) under \(\int_0^T\Ehat[|h_s|]\,ds\).
Since \(\Ehat[\int_0^T |h_s|\,ds]\le\int_0^T\Ehat[|h_s|]\,ds\),
the identity on step processes extends continuously from
\(\mathcal M_G^1\) to \(M_G^1\). This map is injective.
Indeed, by completion, an element \(h\) of the former space has
\(L_G^1\) time sections for almost every \(t\). If its image is zero,
then \(\int_0^T E_P[|h_t|]\,dt=0\) for each \(P\in\cP\).
Taking a countable weakly dense subfamily and using weak continuity
of \(P\mapsto E_P[|h_t|]\) gives \(\Ehat[|h_t|]=0\) for almost every \(t\).

\begin{proposition}[Recovery]\label{prop:recovery}
For \(h\in\mathcal M_G^1\) and \(A=\int_0^\cdot h_s\,ds\),
\[
 \lim_{n\to\infty}\Ehat[\sup_{t\le T}|L^nA(t)-A_t|]
 =\lim_{|\pi|\to0}\Ehat[\sup_{t\le T}|u_t^\pi(A)-A_t|]=0 .
\]
The two-sided discrete test also holds.
\end{proposition}
\begin{proof}
For \(A=\int h\,ds\) and \(\bar A=\int\bar h\,ds\),
sublinearity, the tower property and integration over the triangle
\(0\le t\le s\le T\) give
\[
\Ehat[\sup_u|L^n A(u)-L^n\bar A(u)|]
\le \int_0^T(1-e^{-ns})\Ehat[|h_s-\bar h_s|]\,ds.
\]
For \(u^\pi\), the supremum over \(t\) of the difference is bounded
by the sum of the conditional upper expectations of the absolute
increments of \(A-\bar A\). The tower property bounds the upper
expectation of this sum by \(\int_0^T\Ehat[|h_s-\bar h_s|]\,ds\).
Let \(|h|\le M\) for a bounded adapted step density with partition
\(0=s_0<\cdots<s_m=T\). On \(s_j\le t<s_{j+1}\) the coefficient
on this step is known at \(t\). Its contribution to the penalized
density is \(h_t(1-e^{-n(s_{j+1}-t)})\), using the right-hand value
at a breakpoint. The conditional contribution from later steps has
absolute value at most \(Me^{-n(s_{j+1}-t)}\). Therefore
\(\sup_{u\le T}|L^nA(u)-A_u|\le 2Mm/n\).

In the discrete scheme a completed cell \((t_i,t_{i+1}]\), with
\(t_{i+1}\le t\), has zero error unless a breakpoint \(s_j\) lies
strictly inside it. Such a cell may contain a coefficient that is
unknown at \(t_i\), and contributes at most \(2M|\pi|\) to the
error. There are at most \(m-1\) such cells. If \(t_k\) is the last
grid point at or before \(t\), the sum also omits \(A_t-A_{t_k}\),
whose absolute value is at most \(M|\pi|\). This term is zero at
grid points, including \(T\). Consequently
\[
\sup_{t\le T}|u_t^\pi(A)-A_t|\le (2m-1)M|\pi|.
\]
The stability estimates and step approximation give uniform-in-time
recovery in upper \(L^1\) for densities in \(\mathcal M_G^1\).
Applying discrete recovery to both \(A\) and \(-A\) yields the
two-sided test.

The estimates apply whenever the displayed conditional expectations
and integrals are defined, and give continuous extensions of the
schemes from step densities to \(\mathcal M_G^1\).
\end{proof}

\subsection{Failure of recovery and of convergence}
\begin{theorem}\label{thm:scheme-failure}
On \([0,1]\), for each \(v\in(\alpha,\beta)\) there is a nonincreasing
\(A=\int_0^\cdot h_s\,ds\) with \(h\in M_G^1\setminus\mathcal M_G^1\)
and \(-1\le h\le0\) such that \(A_t=-t\) under the constant-variance
law \(P^{(v)}\). Under this law,
\[
 L^nA(1)\longrightarrow0,\qquad u_1^\pi(A)\longrightarrow0
\]
in \(L^1(P^{(v)})\) as \(n\to\infty\) and \(|\pi|\to0\), respectively,
whereas \(u_1^\pi(-A)=1\) \(P^{(v)}\)-a.s. for every partition.
The two-sided discrete test fails. Neither sequence of terminal
approximations to \(A_1\) converges in \(L_G^1\), for any sequence
of deterministic partitions with vanishing mesh. The terminal
variables \(K_1^n\) also fail to converge in \(L_G^1\), although
\(L^nA+K^n\to A\) in \(S_G^1(0,1)\).
\end{theorem}

\begin{proof}
The construction uses short intervals on which the continuation
can change the volatility and suppress the magnitude of the time
density. Fix \(v\in(\alpha,\beta)\) and put
\begin{align*}
	\delta_j&=2^{-j-2}, & n_j&=\delta_j^{-1},
	& \phi_j(x)&=1\wedge\frac{x^+}{(\beta-v)\delta_j},\\
	H_j(t)&=\int_0^t\phi_j(Q_s-vs)\,ds, &&
	& g_j(t)&=\phi_j(Q_t-vt)e^{-H_j(t)/\delta_j}.
\end{align*}
Each \(g_j\) belongs to \(\mathcal M_G^1\), by boundedness, a
deterministic time Lipschitz bound and \(L_G^1\) time sections.
Since \(g_j=-\delta_j(d/dt)e^{-H_j/\delta_j}\), we have
\(\int_0^1g_j(s)\,ds\le\delta_j\) pathwise. Thus
\(R=\sum_{j\ge1} jg_j\) converges in \(M_G^1\), with tail norm at
most \(\sum_{j>N}j\delta_j\). The positive-part map is Lipschitz.
Set \(f=(1-R)^+\), \(h=-f\), and \(A_t=-\int_0^t f_s\,ds\).
The finite truncations give uniform approximation of \(A\) with
deterministic error bounded by \(\sum_{j>N}j\delta_j\). In particular
\(A\) belongs to the standard \(S_G^p\) spaces for finite \(p\):
the finite truncations have bounded Lipschitz dependence on the
quadratic-variation path and deterministic time modulus, and
quadratic variation can in turn be approximated in \(S_G^p\) by
realized quadratic variation. Under constant variance \(v\), \(A_t=-t\).

At a deterministic time \(t\), let \(P_t^{(v,j)}\)
be the continuation of \(P^{(v)}\) that uses variance
\(\beta\) on
\((t,(t+\delta_j)\wedge 1]\) and \(v\) thereafter.
Under this law, for \(z=(s-t)/\delta_j\) and \(t\le s\le1\),
\[
jg_j(s)=
\begin{cases}
jze^{-z^2/2}, & 0\le z\le 1,\\
je^{-(z-1/2)}, & z\ge 1.
\end{cases}
\]
For \(j\ge2\), this quantity is at least \(1\) on the part of
\([2/j,\log j+1/2]\) reached before the horizon, so \(f\)
vanishes there. The conditional lower expectation is bounded
above by the conditional expectation under \(P_t^{(v,j)}\),
which agrees with \(P^{(v)}\) on \(\mathcal F_t\). Changing variables
on \(0\le z\le (1-t)/\delta_j\) and using \(0\le f\le1\) gives
\[
0\le -\Ehat_t\left[-\int_t^1 n_j e^{-n_j(s-t)}f_s\,ds\right]
\le \int_{[0,\infty)\setminus[2/j,\log j+1/2]}e^{-z}\,dz
\le \frac{2+e^{-1/2}}{j},
\qquad P^{(v)}\text{-a.s.}
\]
For a general large integer \(n\), choose \(j\) with
\(n_j\le n<2n_j\). In the same variable \(z\) the exponential
density becomes \(b e^{-bz}\), where \(b=n\delta_j\in[1,2)\).
Its mass outside the vanishing interval is bounded by
\(2b/j+e^{-b(\log j+1/2)}\le(4+e^{-1/2})/j\).
Integration in \(t\) gives the same bound for \(E_{P^{(v)}}|L^nA(1)|\).

For each sufficiently short cell of length \(d\), choose \(j=j(d)\)
so that \(\delta_j/2<d\le\delta_j\). Use the continuation at its
left endpoint. The integral of \(f\) over the cell is at most
\(2\delta_j/j\le4d/j\). Hence
\[
 0\le -u_1^\pi(A)\le 4/\min_i j(t_{i+1}-t_i)
 \quad P^{(v)}\text{-a.s.}
\]
The minimum tends to infinity as the mesh tends to zero. Staying
at \(v\) attains the upper bound for every increment of \(-A\),
so \(u_1^\pi(-A)=1\) under \(P^{(v)}\) for every partition. Thus the
upper expectation in the two-sided test has limit inferior at least
one. Since \(A_1=-1\) under \(P^{(v)}\), Proposition~\ref{prop:recovery}
also rules out \(h\in\mathcal M_G^1\).

To distinguish failure of recovery from failure of convergence,
fix another constant variance \(a<v\) in \((\alpha,v)\).
From a \(P^{(a)}\)-history at time \(t>0\), every admissible continuation
has \(Q_s-vs\le0\) on
\([t,t+d_a(t)]\cap[0,1]\), where \(d_a(t)=(v-a)t/(\beta-v)\).
Thus \(f=1\) on this interval under every continuation. With
\(b_a(t)=\min\{d_a(t),1-t\}\) and \(0\le f\le1\), the conditional
representation gives
\[
-1\le
\Ehat_t\left[-\int_t^1 n e^{-n(s-t)}f_s\,ds\right]
\le -1+e^{-n b_a(t)},\qquad P^{(a)}\text{-a.s.}
\]
For \(0<t<1\), the upper bound tends to \(-1\).
Hence \(L^nA(1)\to-1\) in \(L^1(P^{(a)})\) by dominated convergence.
For the discrete scheme let \(b=(v-a)/(\beta-v)>0\).
Every cell starting at \(t_i\ge|\pi|/b\) has conditional increment
\(-(t_{i+1}-t_i)\) under \(P^{(a)}\). Earlier cells have total length
at most \(|\pi|(1+b^{-1})\), so
\[
 0\le u_1^\pi(A)+1\le|\pi|(1+b^{-1})\quad P^{(a)}\text{-a.s.}
\]
For either scheme an \(L_G^1\) limit \(X\), even along a subsequence,
would satisfy \(E_{P^{(a)}}X=-1\) for every \(\alpha<a<v\) and
\(E_{P^{(v)}}X=0\). This contradicts weak continuity on \(L_G^1\),
since \(P^{(a)}\Rightarrow P^{(v)}\) as \(a\uparrow v\).

Here \(A\) is bounded and has a deterministic Lipschitz bound in
time. Since its time sections belong to \(L_G^1\), bounded cylinder
approximation at grid points and interpolation give \(A\in S_G^p\)
for every finite \(p\ge1\). Thus the Lipschitz \(G\)-BSDE theory
of \cite{HJPS2014} applies for each \(n\).
To prove nonconvergence of \(K^n\), first estimate the stochastic
integral. Put \(D^n=Y^n-A\)
and \(M^n=\int_0^\cdot Z_s^n\,dB_s\). The discount formula and
\(-1\le h\le0\) give \(|D^n|\le 1/n\) and
\(|dL^nA/dt|\le1\). Under each \(P\), \(M^n\) is a square-integrable
martingale, and the BSDE identity gives
\(E_P[-K_1^n]\le 2+2/n\), uniformly in \(P\). Applying It\^o's
formula to \(|D^n|^2\) under \(P\), with
\(dD^n=dL^nA-dA+dK^n+dM^n\), gives
\[
E_P\int_0^1 |Z_s^n|^2\,dQ_s
\le n^{-2}+2n^{-1}\bigl(2+E_P[-K_1^n]\bigr).
\]
The stochastic integral in that formula has mean zero since
\(D^n\) is bounded. Doob's inequality now gives
\(\Ehat[\sup_{t\le1}|M_t^n|^2]=O(n^{-1})\).
The forward equation reads
\[
 L^nA(t)+K_t^n-A_t=D_t^n-D_0^n-M_t^n .
\]
The right-hand side tends to zero in \(S_G^1\).
Convergence of \(K_1^n\) in \(L_G^1\) would therefore imply convergence
of \(L^nA(1)\) in the same space, a contradiction.
\end{proof}

\paragraph{What the counterexample rules out.}
For this input, \(\Pi_I(A)=\Pi_{\rm osc}(A)=\Pi_{\rm loc}(A)=A\).
In particular, a unique projection can exist even when neither
nonlinear approximation converges in \(L_G^1\). The failure already
occurs at the terminal time. Under \(P^{(v)}\), both approximations have
a limit, but it differs from \(A_1\). The classical sum satisfies
\[
 \sum_i E_{P^{(v)}}[A_{t_{i+1}}-A_{t_i}\mid\mathcal F_{t_i}]
 =-\sum_i(t_{i+1}-t_i)=-1\quad P^{(v)}\text{-a.s.}
\]
At each grid point the nonlinear scheme can choose a new continuation.
The classical scheme uses \(P^{(v)}\) throughout.

\paragraph{The existence question.}
Theorem~\ref{ex:strict} gives explicit inputs that acquire a projection
at each enlargement. For general \(A\in\mathcal V\), it remains open
to characterize \(\Dom(\Pi_{\rm loc})\) by conditions on \(A\) that
can be checked without first finding \(C\in\Ploc\) and \(K\in\cK\)
such that \(A=C+K\). Theorem~\ref{thm:local-unique} guarantees that
any such pair is unique.

\section*{Acknowledgements}

The author used ChatGPT in developing the arguments for the construction
in Section~\ref{sec:projection-example} and rewrote those arguments for
this manuscript. The author is supported by the National Key R\&D Program
of China (No. 2024YFA1013503) and the National Natural Science Foundation
of China (No. 12431017).

%%% ----------------------------------------------------------------------

\renewcommand{\refname}{\large References}{\normalsize \ }

\end{document}